\documentclass[11pt,a4]{article}

\usepackage{amsmath,amssymb,latexsym,proof}

\usepackage{graphicx,epsfig}
\usepackage[a4paper,margin=2.5cm]{geometry}
\usepackage{tikz}  \usetikzlibrary{arrows.meta,calc}

\newtheorem{theorem}{Theorem}
\newtheorem{lemma}{Lemma}[section]

\newtheorem{corollary}[lemma]{Corollary}
\newtheorem{proposition}[lemma]{Proposition}

\newtheorem{definition}{Definition}
\newtheorem{example}[lemma]{Example}
\newtheorem{remark}[lemma]{Remark}

\newcommand{\bl}{\begin{lemma}}
\newcommand{\el}{\end{lemma}}
\newcommand{\bt}{\begin{theorem}}
\newcommand{\et}{\end{theorem}}
\newcommand{\bcor}{\begin{corollary}}
\newcommand{\ecor}{\end{corollary}}
\newcommand{\bp}{\proof{.}}
\newcommand{\ep}{\eop}
\newcommand{\bpr}{\begin{proposition}}
\newcommand{\epr}{\end{proposition}}
\newcommand{\brem}{\begin{remark} \em}
\newcommand{\erem}{\end{remark}}
\newcommand{\bd}{\begin{definition} \em}
\newcommand{\ed}{\end{definition}}
\newcommand{\bex}{\begin{example} \em
}
\newcommand{\eex}{\end{example}}
\newcommand{\beq}{\begin{equation} }
\newcommand{\eeq}{\end{equation}}

\newcommand{\bi}{\begin{itemize}
  }
\newcommand{\ei}{\end{itemize}}
\newcommand{\ben}{\begin{enumerate} }
\newcommand{\een}{\end{enumerate} }

\newcommand{\refeq}[1]{(\ref{#1})}
\newenvironment{enumr}{

\begin{enumerate}     }{\end{enumerate}

}

\newcommand{\benr}{\begin{enumr}
  }
\newcommand{\eenr}{
\end{enumr}}

\newcommand{\ignore}[1]{}

\newcommand{\al}[1]{\forall #1\:}

\newlength{\hilflh}

\newcommand{\reals}{\mathbb{R}}

\renewcommand{\emptyset}{\varnothing}

\newcommand{\cK}{{\mathcal K}}

\newcommand{\fB}{\mathfrak{B}}

\renewcommand{\phi}{\varphi}

\newcommand{\eqv}{\leftrightarrow}

\renewcommand{\Pr}{\mathrm{Pr}}

\newcommand{\GL}{\mathbf{GL}}

\newcommand{\PA}{\mathsf{PA}}

\newcommand{\gn}[1]{\ulcorner #1 \urcorner}

\renewcommand{\models}{\vDash}      

\newcommand{\Imp}{\Rightarrow}

\newcommand{\Var}{\mathrm{Var}}

\newcommand{\iffdef}{\stackrel{\text{def}}{\iff}}

\renewcommand{\leq}{\leqslant}
\renewcommand{\geq}{\geqslant}

\newcommand{\eop}{$\Box$ \protect\par \addvspace{\topsep}}
\newcommand{\proof}[1]{\protect\par\addvspace{\topsep}\noindent {\bf Proof#1}}

\newcommand{\Ch}{\mathsf{C}}
\renewcommand{\leq}{\leqslant}

\newcommand{\mgl}{\mathrm{mGL}}
\newcommand{\ngl}{\overline{\mathrm{m}}\mathrm{GL}}
\renewcommand{\GL}{\mathrm{GL}}   
\newcommand{\Plo}{\mathrm{Plo}}
\newcommand{\fX}{\mathfrak{X}}
\newcommand{\Log}{\mathrm{Log}}

\providecommand{\cl}{\mathrm{cl}}
\providecommand{\iso}{\mathrm{iso}}
\providecommand{\dt}{\boxdot}

\begin{document}

\title{Path-independent choice and monotone G\"odel--L\"ob logic:\\ a preliminary report}
\author{Lev D. Beklemishev \\ Ghent University}

\maketitle

\begin{abstract}
Path-independent choice functions, introduced by C.R.~Plott in 1973, are among the most productive concepts of the theory of choice and stable matching. We argue that such functions are exactly the neighborhood frames of a subnormal (monotone) version of G\"odel--L\"ob logic $\GL$, denoted $\mgl$. The connection reveals parallel features of provability logic and choice theory, including rationalizability of choice and the role of fixed points. We present a neighborhood completeness theorem and a cut-free calculus for $\mgl$, show that the de Jongh--Sambin fixed point theorem fails in $\mgl$, derive the existence of stable sets of contracts from a modal fixed point computation, and give an `aggregated' provability interpretation of $\mgl$.

This work is a preliminary report on the results obtained in cooperation with Vladimir Danilov, Daniyar Shamkanov and Denis Trofimov. The results were presented by the author at the \emph{Maltsev Meeting 2026} conference. Full proofs will appear in subsequent publications.
\end{abstract}

\section{Introduction}

The theory of stable matching in mathematical economics originated in the note of Gale and Shapley~\cite{GalSha62}. The theory is stated in terms of \emph{choice functions}, given by an operation $\Ch$ on the powerset of a set $X$ satisfying certain natural conditions. Intuitively, $\Ch(A)$ represents the preferred choices of an agent who is offered a menu $A\subseteq X$. The condition of \emph{path independence} was introduced by Plott~\cite{Plott73} and turned out to be one of the most fruitful axioms of the theory~\cite{Moulin85,Blair88}. Path-independent choice functions have been studied, in particular, by Aizerman and Malishevski~\cite{AizMal81} and, more recently, by Danilov and Koshevoy~\cite{DanKos05,DanKos09,Dan25}.

In this note we look at these functions from the point of view of modal logic. Path-independent choice functions turn out to be the same thing as neighborhood frames of the logic $\mgl$, obtained from the G\"odel--L\"ob provability logic $\GL$ \cite{Boo93,Smo85} by weakening normality to monotonicity. Below we state the results obtained so far; the more technical  proofs are omitted.

\section{Path-independent choice functions}

A \emph{choice function} on a set $X$ is a map $\Ch:2^X\to 2^X$ such that $\Ch(A)\subseteq A$, for all $A\subseteq X$. The set $\Ch(A)$ consists of the preferred alternatives of the menu $A\subseteq X$; we do not exclude that $\Ch(A)$ is empty for a nonempty $A$. Typically, $X$ is partially ordered by a \emph{preference} relation $\prec$ and $\Ch(A):=\max_\prec(A)$ is the set of all maximal elements of $A$. Such a choice function is called \emph{rational}; it is said to be \emph{rationalized} by $\prec$. This makes sense especially if $X$ is finite or, at least, the order $\prec$ is Noetherian. (Noetherianity asserts that every nonempty subset $A$ of $X$ has a maximal point, in other words, $\max_\prec(A)$ is nonempty.)

A choice function $\Ch$ is \emph{path-independent} \cite{Plott73} if, for all $A,B\subseteq X$,
$$\Ch(A\cup B)=\Ch(\Ch(A)\cup B),$$
that is, the outcome of a choice does not depend on the order in which subsets of alternatives are considered. A choice function rationalized by a Noetherian order is always path-independent, however the opposite is not always true.

Path-independent choice functions satisfy the following two properties:
\ben
\item[] $A\subseteq B \ \Rightarrow\ \Ch(B)\cap A\subseteq \Ch(A)$ \hfill (heredity)
\item[] $\Ch(B)\subseteq A\subseteq B \ \Rightarrow\ \Ch(A)=\Ch(B)$ \hfill (outcast)
\een
Heredity says, figuratively speaking, that if the world champion is Pakistani, then he is also the champion of Pakistan. Outcast says that rejected alternatives do not affect the choice. Aizerman and Malishevski~\cite{AizMal81} proved that these two properties together are equivalent to path independence (for choice functions on finite sets).

\section{Modal algebras, neighborhood and Kripke frames}

The language of propositional modal logic is obtained from that of propositional calculus by adding a new unary connective usually denoted $\Box$. There are three widely used types of semantics of modal logic: algebraic semantics, neighborhood (or topological) semantics and Kripke semantics (see~\cite{ChZa,Chellas80,Pacuit17,She05}). We briefly present all three notions here.

\bd A \emph{modal algebra} is a Boolean algebra $\fB$ equipped with a unary operator $\Box:\fB\to \fB$. A \emph{valuation} on $\fB$ is a map $v:\Var\to \fB$. We interpret propositional variables as elements of $\fB$, Boolean operations as those of $\fB$, and $\Box$ interprets the modality. Thus, $v$ is uniquely extended to a map of the set of all modal formulas to $\fB$. We write $\fB,v\models \phi$ ($\phi$ is \emph{true in $\fB$ under $v$}) if $v(\phi)=1$ in $\fB$.

Let $\cal K$ be a class of modal algebras. The \emph{logic of $\cK$}, $\Log(\cK)$, is the set of all formulas true in all algebras from $\cK$ under all valuations. 
If $L$ is a set of formulas (usually given by axioms and inference rules), then $L$ is said to be \emph{sound} w.r.t.~$\cK$ if $L\subseteq \Log(\cK)$, and \emph{complete} w.r.t.~$\cK$ if $L\supseteq \Log(\cK)$.
\ed

\bd A \emph{neighborhood frame} $\fX$ is a set $X$ equipped with an operator $\Box:2^X\to 2^X$. Formulas on $X$ are interpreted as in the modal algebra $(2^X,\Box)$. Thus, we consider $\fX$ as a modal algebra defined over the field of subsets of $X$, and view the class of neighborhood frames as a subclass of modal algebras.
\ed

\bd A \emph{Kripke frame} $\fX$ is a structure $(X,R)$ where $X$ is a set and $R$ is a binary relation on $X$. We associate with $\fX$ a neighborhood frame by putting $$\Box A:=\{x\in X: \al{y}(xRy \Imp y\in A)\}.$$ The class of Kripke frames is a subclass of neighborhood frames.
\ed

While the binary relation $R$ need not, in general, be an order (or even transitive), in the cases considered below it will be. In the next section we will see how these notions play out if one considers path-independent choice functions as modalities.

\section{Plott logic}

The properties of path-independent choice functions that are expressible by Boolean identities can be studied by means of a propositional logic. The language of \emph{Plott logic} is the propositional language enriched by a unary modality $\Ch$. Informally, we interpret propositions as collections or properties of items, $\Ch(\phi)$ denotes the `preferred  part of $\phi$'.

\begin{definition} \em Plott logic $\Plo$ is given by the following axioms and rules:

\medskip\noindent
\textsc{Axioms:}
\ben
\item[P0.] Classical tautologies;
\item[P1.] $\Ch\phi\to\phi$;
\item[P2.] $\Ch(\phi\lor\psi)\eqv \Ch(\Ch\phi\lor\psi)$;
\een
\textsc{Rules:} \emph{modus ponens} and (E): from $\phi\eqv\psi$ infer $\Ch\phi\eqv\Ch\psi$.
\ed

If a logic $L$ is given by a set of axioms and inference rules, we write  $\vdash_L \phi$ if $\phi$ is provable in $L$. Notation $\Gamma\vdash_L \phi$ means that  there is a proof of $\phi$ from a set of assumptions $\Gamma$ (in addition to the axioms of $L$).

\brem Deduction theorem in Plott logic fails, that is, $\phi\vdash_\Plo \psi$, in general, does not entail $\vdash_\Plo \phi\to \psi$. At the same time, the rule of replacement of a subformula by an equivalent one
 is admissible:
if $\vdash_\Plo \phi\eqv\psi$ then $\vdash_\Plo \theta(\phi)\eqv\theta(\psi)$, for all formulas $\theta(x)$.
\erem

Plott logic formalizes the simplest kind of propositional or equational reasoning about choice. The following lemma gives a few examples of what can be derived.

\bl \label{two}  The following principles are provable in Plott logic:
\begin{enumr}
\item $\Ch\Ch\phi\eqv\Ch\phi$;
\item $\Ch(\phi\lor\psi)\to(\Ch\phi\lor\psi)$;
\item $\Ch(\phi\lor\psi)\land\phi\to\Ch\phi$.
\eenr
\el

\bp\ Statement (i) follows by putting $\psi=\bot$ in P2. To prove (ii) and (iii) notice that $\phi\lor \psi$ is equivalent to $\phi\lor (\psi\land \neg \phi)$. Hence, $\Ch(\phi\lor \psi)$ is equivalent to $\Ch(\phi\lor (\psi\land \neg \phi))$, whence $\Ch(\Ch \phi \lor (\psi\land \neg \phi))$ by P2. Then we infer $\Ch \phi \lor (\psi\land \neg \phi)$ by P1 and hence $\Ch \phi\lor \psi$ and $\Ch \phi \lor \neg \phi$. So, we obtain statements (ii) and (iii), respectively. \ep

The following lemma establishes the derived rules corresponding to the heredity and outcast principles.
\bl \label{rep}
\benr
\item $\phi\to\psi\vdash_{\Plo} \Ch\psi\land\phi\to\Ch\phi$  (heredity);
\item $\Ch\phi\to\psi,\ \psi\to\phi\vdash_{\Plo}\Ch\phi\eqv\Ch\psi$  (outcast).
\eenr
\el

\bp\ (i) From $\phi\to \psi$ we infer $\psi\eqv (\phi\lor \psi)$. Then $\Ch \psi\to\Ch(\phi\lor \psi)$, whence $\Ch \psi\land \phi \to \Ch \phi$ by Lemma~\ref{two} (iii).

(ii) From the two assumptions we obtain $(\Ch \phi\lor \psi)\eqv \psi$ and $(\phi\lor \psi)\eqv \phi$. Then $\Ch \phi\eqv \Ch(\phi\lor \psi)$. However, $\Ch(\phi\lor \psi)\eqv \Ch(\Ch(\phi)\lor \psi)$ by P2. Applying (E) to the first equivalence  we obtain $\Ch(\Ch(\phi)\lor \psi)\eqv \Ch \psi$, whence  $\Ch\phi\eqv\Ch\psi$. \ep

\brem
One can also show that the system axiomatized by P0, P1 and the rules of heredity and outcast derives both P2 and the rule (E), hence it is an alternative axiomatization of Plott logic.
\erem
 


The intended interpretation of formulas of Plott logic is in terms of neighborhood frames we call \emph{Plott spaces}. The corresponding modal algebras will be called \emph{Plott algebras}.
\bd
A \emph{Plott space} is a set $X$ equipped with a path-independent choice function $\Ch$.

A \emph{Plott algebra} is a modal algebra $(\fB,\Ch)$ satisfying the following identities:
\begin{enumr}
\item $\Ch x\lor x=x$ (equivalently, $\Ch(x)\leq x$);
\item $\Ch(\Ch x\lor y)= \Ch (x\lor y)$.
\end{enumr}
\ed

By the familiar Lindenbaum construction (or by one of the general theorems in algebraic logic) one can see that Plott logic is sound and complete w.r.t.\ the class of all Plott algebras. On the other hand, Plott spaces are just neighborhood frames for $\Plo$. The following nontrivial theorem is due to D.~Trofimov.

\bt\label{th:plott-complete} Plott logic is sound and complete w.r.t.\ the class of all (finite) Plott spaces. \et

\section{Plott spaces as scattered pretopologies}

\bd A \emph{pretopology} on $X$ is a family $\tau$ of subsets of $X$ closed under arbitrary unions. In particular, $\emptyset\in\tau$, but not necessarily $X\in\tau$. The sets in $\tau$ are called \emph{open}. If $X$ is open, the pretopology will be called \emph{proper}.\ed

The notions of neighborhood, interior, closure, limit point, isolated point, etc., are defined in the usual way, but they may have some unusual properties. In particular, the closure operator need not be additive: the equation $\cl(A\cup B)=\cl(A)\cup\cl(B)$ may fail. Extensivity $A\subseteq\cl(A)$, idempotence $\cl(A)=\cl(\cl(A))$, and monotonicity of closure all hold.

\bd A pretopology is \emph{weakly scattered} if every nonempty subspace  has an isolated point. A pretopology is \emph{scattered} if the isolated points of each set $A$ are dense in $\cl(A)$, that is, every $a\in\cl(A)$ belongs to the closure of the set of isolated points of $A$. \ed

For topological spaces both notions coincide with the usual notion of scattered space; for pretopologies they are not equivalent. A weakly scattered pretopology is always proper, which need not be the case for a scattered one. However, if a scattered pretopology is proper then it is weakly scattered.

Let $\iso_\tau(A)$ denote the set of isolated points of $A$ w.r.t.~$\tau$.
The following theorem is inspired by the work of Koshevoy and Danilov~\cite{Koshevoy1999,DanKos09} who established some fundamental connections between choice functions, pretopologies and abstract closure operators in the finite case (they did not consider the notion of scattered topology).

\begin{theorem} \label{th:dk}
\benr
\item If $\tau$ is a scattered pretopology on $X$, then $\Ch(A):=\iso_\tau(A)$ is a path-independent choice function.
\item If $(X,\Ch)$ is a Plott space, then there is a unique scattered pretopology $\tau$ on $X$ such that $\Ch(A)=\iso_\tau(A)$ for all $A\subseteq X$.
\eenr
\end{theorem}

A well-known analog of Theorem~\ref{th:dk} for topological spaces, with the topological derivative operator in place of $\Ch$, is due to Esakia~\cite{Esa81} (see also~\cite{BekGab14}). This will be stated more generally for pretopologies in the next section.

Typical examples of scattered (pre)topologies come from Noetherian partial orders $\prec$ on $X$: we consider upsets of $(X,\prec)$ as opens. Noetherianity entails that this topology (called \emph{upset topology}) is scattered. This corresponds, from a logical point of view, to regarding Kripke frames as topological spaces. From the point of view of the theory of choice, Kripke frames correspond to rational choice functions.

Recall that a pretopological space is called \emph{Alexandroff}, if an arbitrary intersection of its open sets is open (in particular, it is a topology).

\ignore{The following observation is well-established in choice theory, but usually only stated for finite spaces~(see~\cite{DanKos09}).

\bl The following conditions are equivalent for arbitrary pretopologies:
\benr
\item $(X,\tau)$ is Alexandroff;
\item $\cl(\bigcup_i A_i) = \bigcup_i\cl(A_i)$ (complete additivity fo closure);
\item $\bigcap_i\Ch_i(A_i) \subseteq \Ch(\bigcup_i A_i)$.
\eenr
\el
}

The following lemma seems to be folklore; it combines Alexandroff's correspondence between Alexandroff spaces and preorders~\cite{Alex37} with the observation that the upset topology of a partial order is scattered iff the order is Noetherian (see, e.g., \cite{BekGab14}).

\bl A scattered topological space is Alexandroff iff it is homeomorphic to the upset topology of some Noetherian partial order.
\el

\bp\ Clearly, the upset topology of a Noetherian partial order is Alexandroff and scattered. Conversely, suppose $(X,\tau)$ is Alexandroff and scattered. Let $\Diamond A$ denote the set of limit points of $A\subseteq X$. Define a binary relation $\prec$ on $X$ by:
$$a\prec b \iff a\in \Diamond\{b\}.$$
Then $\prec$ is transitive by scatteredness.
If $a_0\prec a_1\prec a_2\prec \dots$ is an infinite ascending chain, consider the set $A:=\bigcup_i\{a_i\}$. Then $A\subseteq \bigcup_i\Diamond\{a_i\}\subseteq \Diamond A$ by monotonicity of $\Diamond$. So, $A$ has to be empty by scatteredness which is a contradiction. Therefore, $\prec$ is a Noetherian strict partial order.

Topological derivative $\Diamond$ in Alexandroff spaces is not only additive, but completely additive:
$$\Diamond\bigcup_i A_i = \bigcup_i\Diamond A_i.$$ Using this one can show that $\tau$ coincides with the upset topology on $\prec$.\ep

This delivers a necessary and sufficient condition for a path-independent choice function to be rationalizable. For finite spaces, this has been stated already by Koshevoy and Danilov~\cite{DanKos09}. The more general idea that rationalizability of a choice function corresponds to the property of complete additivity of the associated closure operator has also been well-understood in choice theory.

\bt A path-independent choice function $\Ch$ on $X$ is rationalizable iff the associated scattered pretopology $\tau$ on $X$ is Alexandroff. If $X$ is finite, this is equivalent to $(X,\tau)$ being a topology.
\et

There are natural examples of scattered (even finite) pretopologies that are not rationalizable. It is known that a pointwise union of path-independent choice functions $(\Ch_i)_{i\in I}$ on $X$ is path-independent:
$$\Ch(A):=\bigcup_{i\in I}\Ch_i(A).$$
Even if all $\Ch_i$ are rationalized by finite linear orders, $\Ch$ will not always be rational. In fact,  Aizerman and Malishevski~\cite{AizMal81} showed that any path-independent choice function can be represented as a union of functions rationalized by suitable linear orders on subsets of a finite set $X$.\footnote{Since we allow empty valued choice functions, we allow orders to be defined on proper subsets of $X$.} We will give some concrete examples of such choice functions in Section~\ref{sc:fixpoints}. Danilov, Koshevoy and Savaglio~\cite{DanKosSav} generalized Aizerman--Malishevski theorem to arbitrary, not necessarily finite, sets (using a variant of Zermelo's construction and the axiom of choice).

Another interesting example comes from Koshevoy~\cite{Koshevoy1999}: If $X$ is a finite subset of $\reals^n$, one can consider the choice function $\Ch(A)$ selecting extremal points of the convex hull of $A\subseteq X$. Such a $\Ch$ is path-independent but not always rationalizable.

\section{Monotone G\"odel--L\"ob logic}

Scattered topological spaces are well known to be the topological models of $\GL$, if one reads $\Diamond$ as the derived set operator (see \cite{BekGab14}). Theorem~\ref{th:dk} suggests to treat Plott spaces in the same way. For a Plott space $X$ with the associated pretopology $\tau$ and $A\subseteq X$ let
$$\Diamond_\tau A:=\text{the set of limit points of $A$},\qquad \Box_\tau A:=X\setminus\Diamond_\tau(X\setminus A).$$
Equivalently, in terms of the choice function $\Ch_\tau(A):=\iso_\tau(A)$, $$x\in\Box_\tau A \iff x\in\Ch_\tau((X\setminus A)\cup\{x\}).$$ Conversely, $\Ch_\tau(A)=A\cap\Box_\tau(X\setminus A)$. The operator $\Box_\tau$ is monotone, but in general it neither distributes over intersections nor satisfies $\Box_\tau X=X$.

There are two main reasons to consider $\Box$ or $\Diamond$ as a more basic logical connective than $\Ch$. Firstly, it will allow us to establish the right analogy with modal logic and provability logic in particular. Secondly, and perhaps more importantly, $\Ch$ is definable from $\Box$ by the formula $\Ch(\phi):=\phi\land \Box\neg\phi$. However, $\Box$ is not formula definable from $\Ch$: the definition above refers to points of a given space. In fact, there are some Plott algebras on which $\Ch$ does not correspond to any $\Box$ (as observed by Trofimov). Therefore, the language with $\Box$ is strictly more expressive  than the one with $\Ch$ and allows one to prove more on the propositional level. The important notion of stability in the matching theory is, in fact, formula expressible in terms of $\Box$ which is helpful in solving the stability equation (see Section~\ref{s:stable}).

Danilov~\cite{Dan25,DanSham} convincingly advocates the use of the so-called \emph{desirability operator} $\boxtimes$ that can be expressed in terms of $\Box$ by $\boxtimes \phi:=\Box\neg\phi$. This operator corresponds to the natural notion of \emph{refutability} if we read $\Box$ as provability and is mutually definable with $\Box$. We use $\Box$ here to comply with the established tradition in modal logic.

\bd The system $\mgl$ is formulated in the language with a modality $\Box$ and has the following axioms and rules:

\medskip\noindent
\textsc{Axioms:}
\ben
\item[L1.] classical tautologies;
\item[L2.] $\Box(\Box\phi\to\phi)\to\Box\phi$ (L\"ob's axiom).
\een
\textsc{Rules:} \emph{modus ponens}; $\phi\to\psi\,/\,\Box\phi\to\Box\psi$ (\emph{monotonicity rule}).

\ed

The monotonicity rule can be replaced by the axiom $\Box(\phi\land\psi)\to\Box\phi$ together with the rule (E). Over $\mgl$ the necessitation rule $\phi/\Box\phi$ is equivalent to the axiom $\Box\top$: if $\vdash\phi$ then $\vdash\top\to\phi$, hence $\vdash\Box\top\to\Box\phi$ and $\vdash\Box\phi$. We let $\ngl$ denote $\mgl$ together with $\Box\top$.

The well-known provability logic $\GL$ of G\"odel and L\"ob can be obtained from $\mgl$ by adding the axiom $\Box\top$ and the axiom stating that $\Box$ is multiplicative:

\medskip
$\mathit{(multiplicativity)} \qquad \Box\phi\land\Box\psi \to \Box(\phi\land\psi).$

\medskip
The intended interpretation of $\GL$ is reading $\Box\phi$ as the statement ``$\phi$ is provable in Peano arithmetic''. Famously, Solovay~\cite{Sol76} has shown that $\GL$ is the logic of the Lindenbaum algebra of Peano arithmetic enriched by the operator $\Box_\PA$ mapping $\phi$ to the arithmetical sentence $\Pr_\PA(\gn{\phi})$ asserting the  provability of $\phi$.

The following theorem states that neighborhood frames satisfying $\mgl$  are exactly the scattered pretopologies $(X,\tau)$ taken with their $\Box_\tau$ operator.

\bt \label{th:nframe}
\benr
\item If $\tau$ is a scattered pretopology on $X$, then $\Box_\tau$ is monotone and satisfies L\"ob's axiom.
\item If a monotone $\Box:2^X\to 2^X$ satisfies L\"ob's axiom, then there is a unique scattered pretopology $\tau$ on $X$ such that $\Box =\Box_\tau$.
\eenr
\et

\brem
The logic $\ngl$ corresponds to an important class of \emph{non-empty valued} path-independent choice functions satisfying the condition: if $\Ch(A)\neq\emptyset$ whenever $A\neq\emptyset$. In terms of $\Box$ this condition directly corresponds to the validity of \emph{L\"ob's rule}:
$$\frac{\Box \phi \to \phi}{\phi}.$$
It is easy to see that $\ngl$ is closed under L\"ob's rule and, moreover, adding L\"ob's rule to $\mgl$ derives $\Box \top$: Since $\Box\top\to \top$, by monotonicity $\Box\Box\top\to \Box \top$, whence $\Box\top$ by L\"ob's rule. In terms of scattered pretopologies non-empty valued choice functions correspond to proper pretopologies.
\erem

\medskip
One of the important principles derivable in $\mgl$ is the following:
\bl\label{l:four} $\mgl$ proves the formula $(4^*)$: $\Box\phi\to\Box(\phi\land\Box\phi)$. \el

In the monotone context $(4^*)$ is strictly stronger than the usual form of the transitivity axiom $(4)$: $\Box\phi\to\Box\Box\phi$. Denote $\dt\phi:=\Box\phi\land\phi$.

\bl $\mgl$ can be axiomatized over classical logic by $(4^*)$, the monotonicity rule and the following conditional form of L\"ob's rule:
$$\frac{\dt\phi\to(\Box\psi\to\psi)}{\dt\phi\to\psi}.$$
\el

The following two theorems have been obtained by Shamkanov based on some preliminary work by the author. Their proof is technical and will be published separately.

\begin{theorem}[completeness]\label{th:mgl-complete} $\mgl$ is sound and complete w.r.t.\ $($finite$)$ Plott spaces.
\end{theorem}

\begin{theorem}[cut-elimination] $\mgl$ has a cut-free sequent calculus with the only modal rule
$$\frac{\Box\phi,\ \phi,\ \Box\psi\Rightarrow\psi}{\Box\phi\Rightarrow\Box\psi}.$$
\end{theorem}

In fact, one can take one of the familiar sequent systems, such as $\mathbf{G1cp}$ of Troelstra and Schwichtenberg~\cite{TroSch}, as a system for classical propositional logic underlying the cut-free calculus for $\mgl$.

\bcor
The derivability problem in $\mgl$ is decidable.
\ecor

\bcor Plott logic $\Plo$ is a fragment of $\mgl$ under the translation $\Ch\phi:=\phi\land\Box\neg\phi$. \ecor

 The modal rule for $\mgl$ differs from the familiar modal rule for $\GL$ in that it lacks contexts not only on the right hand side of sequents, but also on the left hand side. This has a peculiar consequence expressed by the following strengthening of the disjunction property of $\GL$ (shared by many standard normal modal logics).

\begin{theorem}[conjunction/disjunction property]
If $\vdash_{\mgl}\Box\phi_1\land\Box\phi_2\to\Box\psi_1\lor\Box\psi_2$, then $\vdash_{\mgl}\Box\phi_i\to\Box\psi_j$, for some $i,j\in\{1,2\}$.
\end{theorem}

\section{The variable-free fragment of $\mgl$}

We call an \emph{$\mgl$-algebra} a Boolean algebra $\fB$ equipped with a unary operator $\Box:\fB\to \fB$ satisfying the axioms and rules of $\mgl$, that is, $\Box$ is monotone and $\Box(\Box x\to x)=\Box x$, for all $x\in \fB$.

The \emph{free $\mgl$-algebra on $n$ generators} $\fB_n$ (or the \emph{Lindenbaum algebra} of the $n$-variable fragment of $\mgl$) can be defined as follows: Consider the set $B_n$ of all $\mgl$-formulas of the variables $\{p_1,\dots, p_{n}\}$ modulo provable equivalence in $\mgl$. Logical operations, including $\Box$, respect the equivalence relation. Hence, they induce on the quotient set $B_n$ the structure of an $\mgl$-algebra we denote $\fB_n$. This algebra satisfies the universal property: every $\mgl$-algebra generated by $\{a_1,\dots,a_{n}\}$ is a homomorphic image of $\fB_n$ by a map sending the equivalence class of $p_i$ to $a_i$. In particular, for $n=0$, the algebra $\fB_0$ has no free generators (it is generated by the constant $\bot$).

We can give an explicit description of the variable-free fragment of $\mgl$ in terms of its Lindenbaum algebra $\fB_0$. This algebra happens to be very close to the one of the variable-free fragment of $\GL$.

Let $\omega+1$ denote the ordinal $\omega\cup\{\omega\}$.
Consider the boolean algebra $\fB$ of finite and cofinite subsets  $A\subseteq\omega+1$, endowed by an operation $\Diamond$ such that
$\Diamond A= (\min A,\omega]$ if $A\cap\omega\neq \emptyset$, $\Diamond\emptyset=\{\omega\}$ and $\Diamond\{\omega\}=\{\omega\}$. Define $\Box A:=\neg\Diamond\neg A$, where $\neg A$ denotes the complement of $A$.

\bt \label{th:varfree} $(\fB,\Box)$ is isomorphic to $\fB_0$, the Lindenbaum algebra of the variable-free fragment of $\mgl$. \et

\bcor
The Lindenbaum algebra of the variable-free fragment of $\ngl$ is isomorphic to that of $\GL$. In particular, in this algebra $\Box$ distributes over finite conjunctions.
\ecor

\section{Fixed points} \label{sc:fixpoints}

Fixed points play an important role both in provability logic and in choice theory, and useful fixed points turn out to be quite similar. Recall that, by the de Jongh--Sambin theorem, for every formula $\phi(x,\vec q)$ in which $x$ only occurs within the scope of $\Box$ there is a formula $\psi(\vec q)$ such that $\vdash_{\GL}\psi\eqv\phi(\psi,\vec q)$, and such a $\psi$ is unique up to provable equivalence \cite{Boo93,Smo85,Ber76}. By virtue of Theorem~\ref{th:varfree} we obtain:

\bt In $\mgl$, formulas in one modalized variable have unique variable-free fixed points. \et

Below we show that for formulas in more than one variable the de Jongh--Sambin fixed point theorem fails in~$\mgl$. However, some of the classical fixed points do exist in $\mgl$:

\bl \label{l:Kreisel}
For any formulas $\psi$ and $\theta$,
\benr
\item \emph{(G\"odel's fixed point)} \quad $\vdash_\mgl\psi\eqv\neg\Box\psi$ iff $\vdash_\mgl\psi\eqv\neg\Box\bot$;
\item \emph{(Kreisel's fixed point)} \quad $\vdash_\mgl\psi\eqv\Box(\psi\to\theta)$ iff $\vdash_\mgl\psi\eqv\Box\theta$.
\eenr
\el
\bp\ Equation (i) is reducible to equation (ii) if one substitutes $\neg\psi$ for $\psi$ in (i) and $\bot$ for $\theta$ in (ii). So, we prove (ii). Clearly, $\Box\theta$ is a fixed point, since substituting $\Box\theta$ for $\psi$ yields essentially an instance of L\"ob's axiom. For the uniqueness we assume $\mgl\vdash \psi\eqv \Box(\psi \to \theta)$ and show $\mgl\vdash \psi\eqv \Box\theta$. Since $\theta\to(\psi\to\theta)$ is a tautology, by monotonicity rule $\Box\theta$ implies $\Box(\psi\to \theta)$, hence $\psi$. In the other direction, $\psi$ implies $\Box(\psi\to\theta)$, hence, by $(4^*)$, $\Box((\psi\to\theta)\land \Box(\psi\to\theta))$. Since $\Box(\psi\to\theta)$ is equivalent to $\psi$ we then obtain $\Box((\psi\to\theta)\land \psi)$ and thus $\Box\theta$ by monotonicity.
\ep

Let $\phi \dashv\vdash \psi$ denote mutual derivability $\phi\vdash_{\mgl}\psi$ and $\psi\vdash_{\mgl}\phi$.
A stronger form of Lemma~\ref{l:Kreisel} is obtained with verbatim the same proof.
\bl
\benr
\item $x\eqv \neg\Box x\dashv\vdash x\eqv \neg\Box\bot$;
\item $x\eqv \Box(x\to p)\dashv\vdash x\eqv \Box p$.
\eenr
\el

As a corollary, the same equations have unique solutions in an arbitrary Plott space, for an arbitrary value of the parameter $p$. On the other hand, some other fixed point equations behave very differently.

\bex
We can show that the equation
\begin{equation}\label{eq:pos}
x\eqv\Box(x\land q)\land\Box(x\land\neg q)
\end{equation}
has no solutions in $\mgl$, that is, there is no formula $\psi(q)$ such that $\mgl$ proves \eqref{eq:pos} with $\psi$ substituted for $x$. Yet, the right hand side of \eqref{eq:pos} is monotone in $x$, hence \eqref{eq:pos} has a solution in every Plott space for every value of the parameter $q$ by the Knaster--Tarski theorem. One can observe that the unique solution of this equation in $\GL$ is the formula $\Box\bot$. However, it is not a solution in $\mgl$.
\eex

Equations in $\mgl$ may fail to have solutions in a finite Plott space.
In the examples below we use Plott spaces of a special kind. Let $K_1,\dots,K_n$ be subsets of $X$, each equipped with a strict linear order $\prec_i$, and let $\Ch(A)$ consist of the greatest elements of the sets $A\cap K_i$, for all $i$ such that a greatest element exists. Then $\Ch$ is path-independent, and $x\in\Box A$ holds iff, for some $i$, $x\in K_i$ and all $y\in K_i$ such that $x\prec_i y$ belong to $A$.

\begin{figure}[t]
\centering
\begin{tikzpicture}[scale=1.5,
	vertex/.style={circle,fill=black,inner sep=2pt},
	mid/.style={circle,draw,fill=white,thick,inner sep=2pt},
	chain/.style={-{Stealth[length=2.4mm]},line width=1pt,shorten >=4pt,shorten <=4pt},
	median/.style={gray!70,dashed,thin}]
	\coordinate (u0) at (0,0);
	\coordinate (u1) at (2,0);
	\coordinate (u2) at (1,{sqrt(3)});
	\coordinate (a) at ($(u0)!0.5!(u1)$);
	\coordinate (c) at ($(u1)!0.5!(u2)$);
	\coordinate (b) at ($(u2)!0.5!(u0)$);
	\draw[gray!30] (u0)--(u1)--(u2)--cycle;
	\draw[median] (u2)--(a) node[pos=.3,right,black!60]{$q_1$};
	\draw[median] (u0)--(c) node[pos=.3,above left,black!60]{$q_3$};
	\draw[median] (u1)--(b) node[pos=.3,above right,black!60]{$q_2$};
	\draw[chain,red!80!black] (a)--(u0);  \draw[chain,red!80!black] (b)--(a);
	\draw[chain,blue!70!black] (c)--(u1); \draw[chain,blue!70!black] (a)--(c);
	\draw[chain,green!50!black] (b)--(u2);\draw[chain,green!50!black] (c)--(b);
	\node[vertex,label=below left:$c_1$] at (u0) {};
	\node[vertex,label=below right:$b_1$] at (u1) {};
	\node[vertex,label=above:$a_1$] at (u2) {};
	\node[mid,label=below:$a$] at (a) {};
	\node[mid,label=left:$b$] at (b) {};
	\node[mid,label=right:$c$] at (c) {};
	\begin{scope}[shift={(-.1,-.75)},font=\footnotesize]
		\draw[red!80!black,line width=1pt] (0,0)--(.25,0) node[right,black]{$K_1:\ b\prec a\prec c_1$};
		\draw[blue!70!black,line width=1pt] (0,-.22)--(.25,-.22) node[right,black]{$K_2:\ a\prec c\prec b_1$};
		\draw[green!50!black,line width=1pt] (0,-.44)--(.25,-.44) node[right,black]{$K_3:\ c\prec b\prec a_1$};
	\end{scope}
\end{tikzpicture}
\qquad\qquad
\begin{tikzpicture}[scale=1.1,
	vertex/.style={circle,fill=black,inner sep=2pt},
	mid/.style={circle,draw,fill=white,thick,inner sep=2pt},
	chain/.style={-{Stealth[length=2.4mm]},line width=1pt,shorten >=4pt,shorten <=4pt},
	median/.style={gray!70,dashed,thin}]
	\coordinate (a)  at (0,0);
	\coordinate (b1) at (2,0);
	\coordinate (b)  at (2,2);
	\coordinate (a1) at (0,2);
	\draw[gray!30] (a)--(b1)--(b)--(a1)--cycle;
	\draw[median] (a)--(a1) node[pos=.5,left,black!60]{$q$};
	\draw[median] (b)--(b1) node[pos=.5,right,black!60]{$\neg q$};
	\draw[chain,red!80!black] (b) to[bend left=14] (a);
	\draw[chain,red!80!black] (a)--(b1);
	\draw[chain,green!50!black] (a) to[bend left=14] (b);
	\draw[chain,green!50!black] (b)--(a1);
	\node[vertex,label=above left:$a_1$] at (a1) {};
	\node[vertex,label=below right:$b_1$] at (b1) {};
	\node[mid,label=below left:$a$] at (a) {};
	\node[mid,label=above right:$b$] at (b) {};
	\begin{scope}[shift={(-.1,-.95)},font=\footnotesize]
		\draw[red!80!black,line width=1pt] (0,0)--(.34,0) node[right,black]{$K_1:\ b\prec a\prec b_1$};
		\draw[green!50!black,line width=1pt] (0,-.3)--(.34,-.3) node[right,black]{$K_2:\ a\prec b\prec a_1$};
	\end{scope}
\end{tikzpicture}
\caption{The Plott spaces of Example~\ref{ex:triangle} (left) and Example~\ref{ex:square} (right). Arrows point to the preferred elements of each chain; dashed lines indicate the values of the parameters.}\label{fig:models}
\end{figure}
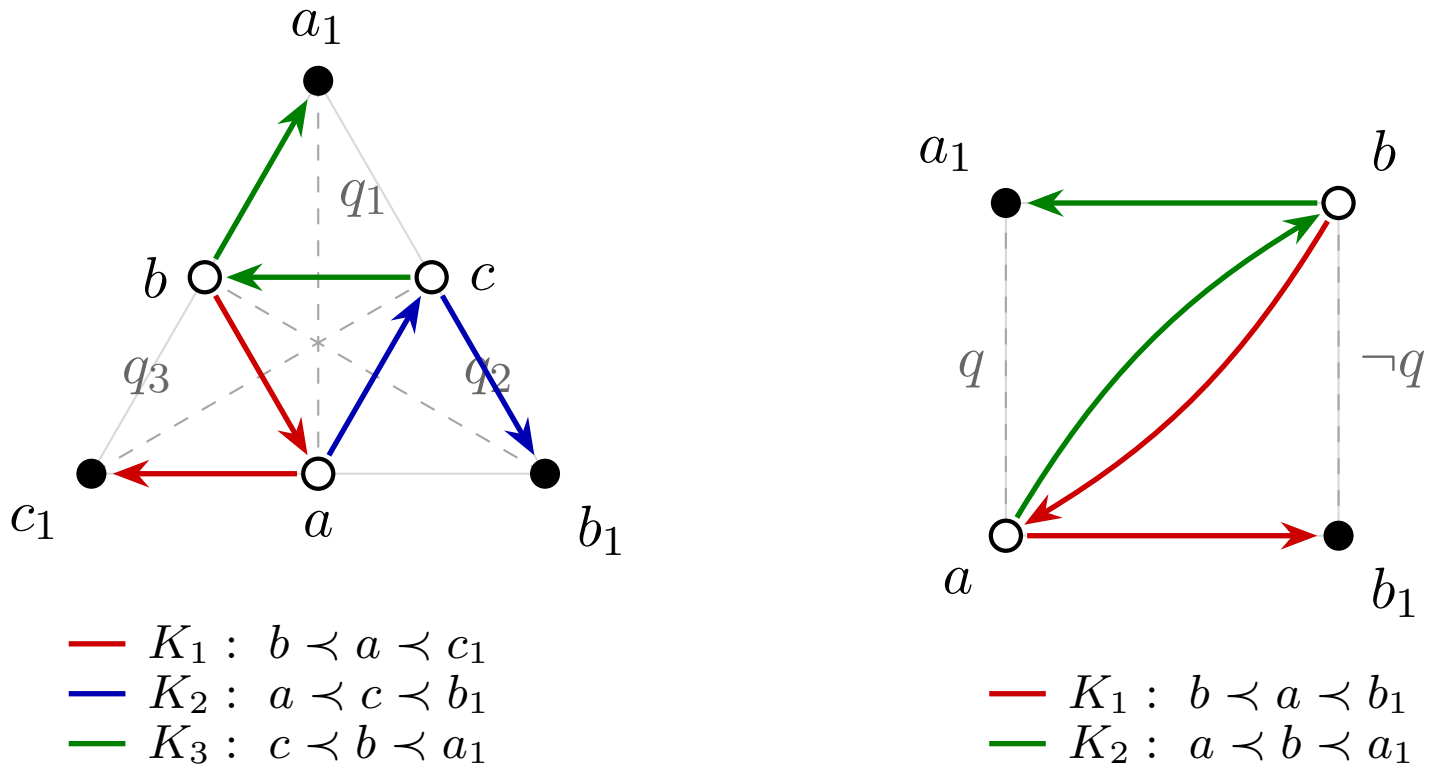

\begin{example}\label{ex:triangle}\em
Let $X=\{a,b,c,a_1,b_1,c_1\}$ with the three chains $K_1:\ b\prec a\prec c_1$, $K_2:\ a\prec c\prec b_1$ and $K_3:\ c\prec b\prec a_1$, see Figure~\ref{fig:models} (left). Let $q_1=\{a,a_1\}$, $q_2=\{b,b_1\}$, $q_3=\{c,c_1\}$. Then the equation
$$x\eqv\Box\neg(x\land q_1)\land\Box\neg(x\land q_2)\land\Box\neg(x\land q_3)$$
has no solutions $x\subseteq X$.
\end{example}

\begin{example}\label{ex:square}\em
Let $X=\{a,b,a_1,b_1\}$ with the two chains $K_1:\ b\prec a\prec b_1$ and $K_2:\ a\prec b\prec a_1$, see Figure~\ref{fig:models} (right), and let $q=\{a,a_1\}$. Then the equation
\begin{equation}\label{eq:square}
x\eqv\Box\neg(x\land q)\land\Box\neg(x\land\neg q)
\end{equation}
has exactly two solutions in $X$: $x_1=\{a,a_1,b_1\}$ and $x_2=\{b,a_1,b_1\}$. Thus, unlike the fixed points in $\GL$, solutions of \eqref{eq:square} need not be unique. However, \eqref{eq:square} is solvable in every Plott space. This equation is a single-modality analog of the stability equation and the existence of solutions is proved in the same way, see Section~\ref{s:stable}.\footnote{Equations in the examples are found by the author; the models represented in Figure 1 are found with the aid of Claude Fable 5.1.}
\end{example}

\section{Stable matching}\label{s:stable}

Consider a firm $F$ and a worker $W$ who want to conclude some contracts from a set $E$. Each of them has a path-independent choice function on $E$, so we deal with a bimodal Plott space $(E,\Ch_F,\Ch_W)$ and with the corresponding modalities $\Box_F$, $\Box_W$, each of which satisfies $\mgl$.
It is an important insight that the notion of stability of a set of contracts is expressible in the language of $\mgl$.
\bd
A contract $c\in E$ is \emph{desirable for $F$ given $S\subseteq E$} if $c\in\Ch_F(S\cup\{c\})$. The set of all such contracts is $\Box_F\neg S$. A set $S\subseteq E$ is \emph{stable} if $S=\Ch_F(S)$, $S=\Ch_W(S)$ and there is no contract $c\in E\setminus S$ that is desirable given $S$ for both $F$ and $W$.
\ed
Thus, stability of $S$ is equivalent to $S$ satisfying the \emph{stability equation}
\begin{equation}\label{eq:stable}
S=\Box_F\neg S\land\Box_W\neg S.
\end{equation}
Blair~\cite{Blair88}, generalizing Gale and Shapley~\cite{GalSha62}, showed that stable sets always exist; see also~\cite{Fleiner03}.\footnote{Looking at equation \refeq{eq:stable} from the point of view of provability logic  reveals a similarity with the so-called Jeroslow~\cite{Jer73} (and G\"odel) fixed points. In fact, if $\Box_F$ and $\Box_W$ represent provability operators in two different theories $F$ and $W$, then \refeq{eq:stable} would be equivalent to the fixed point equation $S=\Box\neg S$ where $\Box$ corresponds to the intersection of theories $F$ and $W$.} The proof was further simplified by Danilov and Shamkanov~\cite{DanSham}. We give a strikingly simple argument that solves \eqref{eq:stable} by a computation in bimodal $\mgl$ found by Shamkanov (\cite{DanSham} presents a logic-free version of this argument with more details).

\begin{theorem}[Blair] Equation \eqref{eq:stable} has a solution in every bimodal Plott space.
\end{theorem}

\bp\
Write $\Box_0,\Box_1$ for $\Box_F,\Box_W$, and let $S_0:=\Box_0\neg S$ and $S_1:=\Box_1\neg S$, so that \eqref{eq:stable} reads $S=S_0\land S_1$. Then
$$S_0=\Box_0(\neg S_0\lor\neg S_1)=\Box_0(S_0\to\neg S_1).$$
By Kreisel's fixed point (with $S_1$ as a parameter) this is equivalent to $S_0=\Box_0\neg S_1$. Similarly, $S_1=\Box_1\neg S_0$, whence
\beq \label{eq:stab1} S_1=\Box_1\Diamond_0S_1. \eeq
Both $\Box_1$ and $\Diamond_0$ are monotone, hence equation~\refeq{eq:stab1} has a solution by the Knaster--Tarski theorem. Given such an $S_1$, we put $S_0:=\Box_0\neg S_1$ and $S:=S_0\land S_1$; reading the above equivalences backwards we obtain \eqref{eq:stable}. \ep

The proof of the preceding theorem, in fact, yields more.
By the Knaster--Tarski theorem, solutions $S_1$ of equation~\refeq{eq:stab1} form a complete lattice under inclusion. Moreover, the map $S\mapsto \Box_1\neg S=S_1$ is a bijection between solution sets of \refeq{eq:stable} and \refeq{eq:stab1}: the inverse map is $S_1\mapsto S_1\land\Box_0\neg S_1=S$. Hence, the set of all solutions $S$ of \eqref{eq:stable} is a complete lattice under the inclusion ordering shifted by the bijection:
$$A\leq_1 B\iff \Box_1 \neg A\subseteq \Box_1 \neg B \iff \Diamond_1 B\subseteq \Diamond_1 A.$$ This ordering is analogous to the \emph{consistency strength} ordering on formal systems widely studied in mathematical logic. In matching theory one usually considers a related \emph{Blair ordering} $$A\preccurlyeq_1 B \iffdef A\subseteq B\lor\Diamond_1 B, $$ which is generally stronger, but coincides with $\leq_1$ on stable sets. This is yet another interesting parallel between the two fields.\footnote{The given definition of the Blair ordering means that $A$ is contained in the closure of $B$ and is equivalent to the original definition in terms of the choice function: $\Ch(A\cup B)\subseteq B$, see~\cite{DanSham}.}

\brem
The same computation applies to equation \eqref{eq:square}: letting $y_0:=\Box\neg(x\land q)$ and $y_1:=\Box\neg(x\land\neg q)$ one obtains $y_0=\Box\neg(y_1\land q)$ and the monotone equation $y_1=\Box(q\lor\Diamond(y_1\land q))$. In contrast, the three-sided analog of stability considered in Example~\ref{ex:triangle} need not be solvable.
\erem

\section{Aggregated provability}

Let $\GL_n$ denote the modal logic with $n$ modalities $\Box_1,\dots,\Box_n$, each of which satisfies the axioms and rules of $\GL$. Consider the translation $\phi\mapsto\phi^n$ of the language of $\mgl$ into that of $\GL_n$ that commutes with the Boolean connectives and maps $\Box\phi$ to $\Box_1\phi^n\lor\dots\lor\Box_n\phi^n$. Thus, $\Box\phi$ is read as `$\phi$ is provable in at least one of the given $n$ theories'. The following result has been obtained by Denis Trofimov in his undergraduate course project and will be published elsewhere.

\begin{theorem}\label{th:distr}
\benr
\item $\vdash_{\ngl}\phi$ iff $\vdash_{\GL_n}\phi^n$ for all $n\geq 1$.
\item The same holds with $\GL.3$ in place of $\GL$.
\item The number $n$ can be bounded in terms of the size of $\phi$, but not by a constant.
\eenr
\end{theorem}

Theorem~\ref{th:distr} is a logical analog of the theorem of Aizerman and Malishevski~\cite{AizMal81}: every non-empty valued path-independent choice function can be represented as a union of choice functions rationalized by linear orders on a finite set $X$. Statements (i) and (ii) de facto follow from Aizerman--Malishevski theorem and Theorem~\ref{th:mgl-complete}.

\section{Conclusion}
We have presented some results that show intrinsic connections between two completely different areas: provability logic and the theory of choice. The two fields have been developed independently, with different motivations and terminology, at least since the 1950s, apparently without being aware of each other. However, the underlying mathematical structures, as we have seen,  happen to be very close.

We believe that the modal logic methods used here need not be restricted to the study of path-independent choice functions only. Other types of  choice functions axiomatically studied in choice theory are related to modal logics. This calls for the investigation of the properties of new (subnormal) modal logics with interpretations in mathematical economics, as well as searching for new understandings in choice theory coming from modal logic.

\bibliographystyle{plain}
\bibliography{ref-all2,plott-extra}

\end{document}